\documentclass[reqno]{amsart}

\usepackage[dvipsnames]{xcolor}
\usepackage{amsmath}
\usepackage{enumerate}
\usepackage{enumitem}
\usepackage{amssymb}
\usepackage{extarrows}
\usepackage{amsthm}
\usepackage{thmtools}
\usepackage{mathrsfs}
\usepackage[colorlinks, linkcolor = SeaGreen, citecolor = SeaGreen]{hyperref}
\usepackage{bm}
\usepackage{tikz-cd}
\usepackage{graphicx}
\hypersetup{colorlinks = true}

\newtheorem{thm}{Theorem}[section]
\newtheorem{definition}[thm]{Definition}
\newtheorem{lem}[thm]{Lemma}

\newtheorem{prop}[thm]{Proposition}

\theoremstyle{definition}

\theoremstyle{remark}

\newcommand{\D}{\mathbb D}
\newcommand{\DD}{\mathcal D}

\newcommand{\C}{\mathbb C}

\numberwithin{equation}{section}

\title[Spectrum of Toeplitz operators on $\mathcal D$]{The spectrum of Toeplitz operators  on the Dirichlet space}

\author[Luo]{Shuaibing Luo}
\address{School of Mathematics, Hunan University, Changsha, 410082, P. R. China}
\email{sluo@hnu.edu.cn}

\author[Wang]{Jiawei Wang}
\address{School of Mathematical Sciences, Inner Mongolia University, Hohhot, 010021, P. R. China}
\email{jiaweiwang1516@163.com}

\author[Zhao]{Xianfeng Zhao}
\address{College of Mathematics and Statistics, Chongqing University, Chongqing, 401331, P. R. China}
\email{xianfengzhao@cqu.edu.cn}


\makeatletter

\newcommand{\Rmnum}[1]{\expandafter\@slowromancap\romannumeral #1@}
\@namedef{subjclassname@2020}{\textup{2020} Mathematics Subject Classification}
\makeatother
\date{\today}

\begin{document}
\begin{abstract}
In this paper, we consider the class of bounded Toeplitz operators with harmonic symbols of the form $\varphi=f+\overline{g}$ on the Dirichlet space, where $f$ is in the Dirichlet space and $g$ is in the Bergman space. This class includes all bounded Toeplitz operators on the Dirichlet space previously studied in the literature.
Using the spectral properties of Toeplitz operators on the Hardy space, we prove that the spectrum of every operator in this class is connected and coincides with its Weyl spectrum.
\end{abstract}
\maketitle

\section{Introduction}\label{S1}
Let $\mathbb D$ be the open unit disk in the complex plane $\mathbb C$ and $\overline{\mathbb D}$ be its closure.
Let $dA=\frac{1}{\pi}dxdy$ be the normalized area measure on $\mathbb D$.
The Sobolev space $L^{1,2}=L^{1,2}(\mathbb D, dA)$ is the completion of the smooth functions on $\mathbb D$ having finite norm:
$$
\|f\|_{L^{1,2}}=\left[\left|\int_{\mathbb D}f(z)\,dA(z)\right|^2+\int_{\mathbb D}
\left|\frac{\partial f}{\partial z}(z)\right|^2\,dA(z)+\int_{\mathbb D}\left|\frac{\partial f}{\partial\overline z}(z)\right|^2\,dA(z)\right]^{\frac{1}{2}}.
$$
The inner product on  $L^{1,2}$ is given by
\begin{align*}
\langle f,g\rangle_{L^{1,2}}
&=\left(\int_{\mathbb D}f(z)\,dA(z)\right)\overline{\left(\int_{\mathbb D}g(z)\,dA(z)\right)}+\int_{\mathbb D}\frac{\partial f}{\partial z}(z)
\overline{\Big(\frac{\partial g}{\partial z}(z)\Big)}\,dA(z)\\
&\ \ \ \  +\int_{\mathbb D}\frac{\partial f}{\partial\overline z}(z)\overline{\Big(\frac{\partial g}{\partial\overline z}(z)\Big)}\,dA(z).
\end{align*}

The Dirichlet space $\mathcal D$ is the closed subspace of $L^{1,2}$ consisting of analytic functions $f$ satisfying $f(0)=0$. Thus the induced norm and inner product on $\mathcal D$ are given by
$$
\|f\|_{\mathcal D}^2=\int_{\mathbb D}|f'(z)|^2\,dA(z)
\ \ \ \ \text{and} \ \ \ \
\langle f,g\rangle_{\mathcal D}=\int_{\mathbb D}f'(z)\overline{g'(z)}\,dA(z),
$$
respectively.  Expanding $f\in \mathcal D$ into the Taylor series $f(z)=\sum\limits_{n=1}^{\infty}a_nz^n$, we have
\begin{equation}\label{coefficient formula}
\|f\|_{\mathcal D}^2=\sum_{n=1}^{\infty}n|a_n|^2.
\end{equation}

Let $L_a^2$ denote the Bergman space, that is, the subspace of
$L^2(\mathbb D)=L^2(\mathbb D,dA)$ consisting of functions analytic on $\mathbb D$. If $f(z)=\sum\limits_{n=0}^{\infty}a_nz^n\in L_a^2$, then we have
\begin{equation}\label{norm-Bergman}
\|f\|_{L_a^2}^2=\sum\limits_{n=0}^{\infty}\frac{|a_n|^2}{n+1}.
\end{equation}
Moreover, note that $f'\in L_a^2$ whenever $f\in \mathcal D$.

From the definition of the Dirichlet space $\mathcal D$, we see that the collection of analytic polynomials vanishing at the origin (denoted by $\mathcal P_0$) is dense in $\mathcal D$, and $\{\frac{z^n}{\sqrt n}\}_{n=1}^\infty$ forms an orthonormal basis for $\mathcal D$.
Furthermore, $\mathcal D$ is a reproducing kernel Hilbert space and the reproducing kernel  (at $z\in \mathbb D$) for $\mathcal D$ is
$$
K_z(w)=\sum_{n=1}^{\infty}\frac{w^n\overline z^{\,n}}{n}
=\log\left(\frac{1}{1-\overline {z} w}\right),\qquad w\in\mathbb D.
$$

Let $P$ be the orthogonal projection from $L^{1,2}$ onto $\mathcal D$.  Then using the reproducing property and the inner product formula yields
\begin{equation}\label{projection-Dirichlet}
Pf(z)
=\langle Pf,K_z\rangle_{\mathcal D}
=\langle f,K_z\rangle_{L^{1,2}}
=\int_{\mathbb D}\frac{\partial f}{\partial w}(w)\overline{\Big(\frac{\partial K_z}{\partial w}(w)\Big)}\,dA(w), \ \ \ \ z\in \mathbb D.
\end{equation}
For a function $\varphi\in L^{1, 2}$, the Toeplitz operator with symbol $\varphi$ is densely defined by
$$T_{\varphi} f=P(\varphi f)$$
for $f\in \mathrm{Dom}(T_{\varphi})=\{g\in \mathcal D: \varphi g\in L^{1, 2}\}.$
For $\varphi \in L^{1,2}$ and $f\in \mathrm{Dom}(T_\varphi)$, we have by  \eqref{projection-Dirichlet} that
\begin{align*}
T_\varphi f(z) = \int_\D \frac{\partial(\varphi f)(w)}{\partial w}\overline{\Big(\frac{\partial K_z(w)}{\partial w}\Big)} dA(w), \ \ \ \ z\in \mathbb D.
\end{align*}

Luo and Xiao \cite[Theorem 2.2]{LX18} proved that for any $\varphi\in L^{1, 2}$, the Toeplitz operator $T_\varphi$ is bounded on $\mathcal D$ if and only if the harmonic extension (Poisson integral) $\Phi$ of the boundary function  of $\varphi$, denoted by $\varphi|_{\partial \mathbb D}$,  is bounded on $\mathbb D$ and $|\frac{\partial \Phi}{\partial z}|^2 dA$ is a Carleson measure for the Dirichlet space $\mathcal D$; that is, there is a constant $C > 0$ such that
\begin{align*}
\int_{\D} |f(z)|^2 \left|\frac{\partial \Phi}{\partial z}(z)\right|^2 dA(z) \leqslant C \|f\|_{\mathcal D}^2
\end{align*}
for all $f \in \mathcal D$. Moreover, they proved that  for any $\varphi \in L^{1, 2}$, if the Toeplitz operator $T_{\varphi}$ is bounded on $\mathcal D$, then $T_\varphi$ is determined by $\varphi|_{\partial \mathbb D}$ and $T_{\varphi}=T_{\Phi}$. This leads naturally to
the consideration of harmonic symbols, which need not belong to $L^{1,2}$.

On the other hand, Kujur and Reza \cite[Theorem 1.1]{KR} characterized the bounded linear operators on $\mathcal D$ satisfying
$$
T_{\overline z}TT_z=T
$$
as Toeplitz operators with bounded harmonic symbols whose analytic derivatives induce Carleson measures for
$\mathcal D$. The relationship between the boundedness of Toeplitz operators on the Dirichlet space and the aforementioned Carleson measure condition has been discussed in \cite{LX18} and \cite{KR}.
For symbols of the form \(\varphi = f + \overline{g}\), with \(f \in \mathcal{D}\) and \(g \in L_a^2\), the authors in \cite{FGLW} proved that the operator defined by
\begin{align}\label{T_varphi}
T_\varphi p(z) = \int_\D \frac{\partial(\varphi p)(w)}{\partial w}\overline{\Big(\frac{\partial K_z(w)}{\partial w}\Big)} dA(w)  \ \ \  \ (p \in \mathcal P_0)
\end{align}
is bounded on \(\mathcal{D}\) if and only if \(\varphi \in \mathcal{A}\). Here, $\mathcal P_0$ is the set of analytic polynomials vanishing at the origin,
\begin{align*}
\mathcal A = \left\{\varphi \in h^\infty(\D): \left|\frac{\partial \varphi}{\partial z}\right|^2 dA \text{ is a Carleson measure for }~ \mathcal D\right\}
\end{align*}
and $h^\infty(\D)$ denotes the space of bounded harmonic functions on $\D$.
Thus the class of bounded Toeplitz operators introduced in (\ref{T_varphi}) includes all bounded Toeplitz operators on \(\mathcal D\) previously considered in the literature \cite[Theorem 2.2]{LX18}.

Based on the discussion in the preceding two paragraphs, we consider the following densely defined operators.
 \begin{definition}\label{DT-definition}
  For $f \in \mathcal D$, $g \in L^2_a$ and  $\varphi = f + \overline{g}$, the Toeplitz operator $T_\varphi$ with symbol $\varphi$ is a densely defined operator on  $\mathcal D$ given by
\begin{align}\label{definition}
T_\varphi p(z) = \int_\D \frac{\partial(\varphi p)(w)}{\partial w}\overline{\Big(\frac{\partial K_z(w)}{\partial w}\Big)} dA(w), \quad\, \ p \in \mathcal P_0, \ \ \ \ z\in \mathbb D.
\end{align}
\end{definition}

For further details about the Dirichlet space  and Toeplitz operators acting on this space, we refer the readers to \cite{RochbergWu1992, Cao1999, ChenNguyen2010, LeeZhu2011, Yu10}.

We will use Toeplitz operators on the Hardy space to investigate the spectra of Toeplitz operators on the Dirichlet space $\mathcal D$ in Section \ref{sec:connectedness}. Let us first recall some preliminaries concerning the Hardy space and Toeplitz operators on this space.  Let $dm(e^{\mathrm {i} t})=\frac{dt}{2\pi}$ be the normalized arc length measure on $\partial\D=\{z\in\C:|z|=1\}$. The Hardy space $H^2$ is defined by
$$
H^2=\left\{f\in L^2(\partial \D,dm): \int_{\partial \D}f(z)\overline{z}^{\,n}\,dm(z)=0 \text{ for all } n<0\right\},
$$
which is a closed subspace of $L^2(\partial \D)=L^2(\partial \D,dm)$, equipped with the inherited norm. Usually, we identify each function in $H^2$ with its analytic extension to $\mathbb D$.
Every $f\in H^2$ has the Fourier expansion $ f(z)=\sum\limits_{n=0}^{\infty}a_nz^n$, and Parseval's identity yields
\begin{equation}\label{norm-Hardy}
\|f\|_{H^2}^2=\sum\limits_{n=0}^{\infty}|a_n|^2.
\end{equation}
Let $\mathbb P$ be the orthogonal projection from $L^2(\partial\mathbb D)$ onto $H^2$. For $\psi\in L^\infty(\partial\D)=L^\infty(\partial\D, dm)$, the
Toeplitz operator with symbol $\psi$ on the Hardy space  is defined by
$$
\mathbb T_\psi f=\mathbb P(\psi f), \qquad f\in H^2.
$$

Recall that every bounded harmonic function $\varphi$ on $\mathbb D$ is the harmonic extension of a function $\varphi^*\in L^\infty(\partial\D)$. Indeed, $\varphi^*$ is the radial limit of $\varphi$; see page 5 of \cite{Dur} if necessary.
Let $h\in\mathcal D$, and let $\varphi=f+\overline{g}$ with $f\in \mathcal D$ and $g\in L_a^2$. By (\ref{coefficient formula}), we have  $\frac{h}{z}\in H^2$. Starting from (\ref{definition}), we shall prove in Lemma \ref{Bergman-Dirichlet eq} that
$$
T_{\varphi} h
=z\mathbb P\left(\varphi^*\frac{h}{z}\right)
=z\mathbb T_{\varphi^*}\left(\frac{h}{z}\right)
$$
whenever $T_{\varphi}$ is bounded on $\mathcal D$. This identity will allow us to compare the Toeplitz operator
$T_{\varphi}$ on $\mathcal D$ with the Toeplitz operator $\mathbb T_{\varphi^*}$ on $H^2$.

Let $\mathbf{P}$ be the orthogonal projection from $L^2(\mathbb D)$ onto $L_a^2$. For $\varphi\in L^\infty(\mathbb D)=L^\infty(\mathbb D, dA)$, the Toeplitz operator with symbol $\varphi$ on the Bergman space $L_a^2$ is defined by
$$
\mathbf {T}_\varphi f=\mathbf{P}(\varphi f), \qquad f\in L_a^2.
$$
For a more detailed discussion of Toeplitz operators on the Hardy and Bergman spaces, see \cite{Zhu}.

Characterizing the spectrum of a Toeplitz operator in terms of analytic or topological properties of its symbol is an important and challenging problem in the theory of Toeplitz operators.  On the Hardy space, Wintner's theorem \cite[Theorem~7.21]{Douglas} identifies the spectrum of an analytic Toeplitz operator with the closure of the range of its symbol. For a continuous symbol $\varphi\in C(\partial\D)$, the spectrum of $\mathbb T_\varphi$ has the geometric description (see \cite[Corollary~7.28]{Douglas}):
$$
\sigma(\mathbb T_\varphi)=\varphi(\partial\D)\cup\left\{\lambda\in\mathbb C\backslash\varphi(\partial\D):\operatorname{wind}(\varphi(\partial\D),\lambda)\ne0\right\},
$$
where $\operatorname{wind}(\varphi(\partial\D),\lambda)$ denotes the winding number of the curve $\varphi(\partial\D)$ about $\lambda$.  Although such a description is not available for arbitrary bounded symbols, Widom \cite{Widom} proved that the spectrum of every bounded Toeplitz operator on the Hardy space is connected. The analogous connectedness result for the essential spectrum was established in \cite[Theorem~7.45]{Douglas}.
For Toeplitz operators on the Bergman space, bounded harmonic symbols can produce a different spectral behavior. On the one hand, McDonald and Sundberg showed in  \cite{McS} that the spectrum and essential spectrum of $\mathbf{T}_\varphi$  are both  connected when $\varphi$ is a bounded  real-valued harmonic function on $\mathbb D$; on the other hand, Sundberg and Zheng \cite{SZ2010} constructed a rational function $q$ on $\mathbb D$ such that the spectrum of $\mathbf{T}_{\overline{z}+q}$ has at least one isolated point and hence is disconnected. Guo, Zhao and Zheng \cite{ZZ2016, GZZ2023} further proved that $\sigma(\mathbf{T}_{\overline z+p})$ is connected when $p$ is an analytic polynomial of degree at most two. Moreover, they showed that for each integer $k>2$, there exists a  polynomial $p$ of degree $k$ such that the spectrum of $\mathbf{T}_{\overline{z}+p}$ has at least one isolated point but has at most finitely many isolated points. These results show that harmonicity alone does not ensure spectral
connectedness for Toeplitz operators on the Bergman space $L_a^2$.

However, relatively little is known about the spectrum of Toeplitz operators on the Dirichlet space. In 1999, Cao \cite{Cao1999} studied the essential spectra of Toeplitz operators with symbols in $C^1(\overline{\mathbb D})$ or $H_1^\infty+C^1(\overline{\mathbb D})$ on the Dirichlet space. Here, $$H_1^\infty=\{\varphi  \ \text{is \ analytic \ on} \ \mathbb D: \varphi'\in L^\infty(\mathbb D)\}$$
and
$$C^1(\overline{\mathbb D})=\Big\{\varphi: \varphi, \frac{\partial \varphi}{\partial z}, \frac{\partial\varphi}{\partial \overline{z}}\in C(\overline{\mathbb D})\Big\}.$$
Cao, He and Zhu \cite{CHZ2018} determined the spectrum and essential spectrum of multiplication operators on Hardy--Sobolev spaces. Their results include the Dirichlet space and yield that the spectrum of the Toeplitz operator with symbol $\varphi$ is the closure of $\varphi(\mathbb D)$ for every multiplier $$\varphi\in M(\mathcal D)=\big\{\varphi\text{ is analytic on }\mathbb D: f\mapsto\varphi f\text{ is bounded on }\mathcal D\big\}.$$
Thus the spectrum is connected for Toeplitz operators with multiplier symbols on $\mathcal D$. For harmonic symbols, Lin, Zhang and Zheng \cite{LZZ} established Fredholm criteria and index formulas for Toeplitz operators on $\mathcal D$. In particular,  they established that the spectrum of the Toeplitz operator with symbol $\varphi \in M(\mathcal D)+\overline{\mathcal P}$ is
$$
\begin{aligned}
\bigcap_{0<r<1} \mathrm{clos}[\varphi(\mathbb D\backslash r\mathbb D)]\cup \big\{ \lambda: \operatorname{wind}(\varphi (r\partial\mathbb D),\lambda)\ne0 \text{ for }r\text{ sufficiently close to }1
\big\},
\end{aligned}
$$
where $\mathcal P$ is the space of analytic polynomials and $\overline{\mathcal P}$ is the complex conjugate of $\mathcal P$.
The above formula agrees with the corresponding Hardy space formula and implies that the spectrum of the Toeplitz operator with symbol in $ M(\mathcal D)+\overline{\mathcal P}$ on $\mathcal D$
is connected.

We emphasize that whether the Dirichlet space under consideration contains constant functions affects the connectedness of the spectrum of Toeplitz operators on it. In fact,
Li, Zhang and Zheng \cite{LiZZ2019} studied kernels and spectral properties  of Toeplitz operators on the Dirichlet space containing constants, equipped with the norm
$$
\left[|f(0)|^2+\int_{\mathbb D}|f'(z)|^2\,dA(z)\right]^{\frac12}.
$$
More precisely, they showed that the spectrum of a Toeplitz operator with symbol given by the sum of an analytic polynomial of degree at most two and the conjugate of a linear polynomial is connected, whereas Toeplitz operators with general harmonic polynomial symbols may have disconnected spectra.

In this paper, we investigate the spectrum of Toeplitz operators with harmonic symbols on the Dirichlet space whose functions vanish at the
origin. Our first main result is the following:

\begin{thm}\label{thm:main}
Let $\varphi=f+\overline{g}$ with $f\in \mathcal D$ and $g\in L_a^2$, and suppose that $T_\varphi$ is a  bounded  Toeplitz operator on the Dirichlet space $\mathcal D$. Then $\sigma(T_\varphi)$ is connected.
\end{thm}

The proof of the above theorem will be given in Section \ref{sec:connectedness}. It is based on representing $T_{\varphi}$ on $\mathcal D$ as the restriction to an invariant subspace of a Toeplitz operator on the Hardy space, together with a comparison of essential spectra, Fredholm theory, and contour integrals involving the resolvent.

Clearly,  Theorem \ref{thm:main} holds for symbols of the form:
$$
\varphi=f+\overline {g}, \qquad f\in M(\mathcal D), \ \   \ \  f(0)=0,\ \ \ \  g\in H^\infty.
$$
Theorem \ref{thm:main} therefore extends the connectedness result of Lin, Zhang and Zheng \cite{LZZ} from conjugate analytic polynomials to bounded conjugate analytic functions.

Another aim of this paper is to prove that the spectrum of any bounded Toeplitz operator defined in Definition \ref{DT-definition} coincides with its Weyl spectrum. Before presenting the second main theorem, we first recall the definition of the Weyl spectrum of a bounded linear operator.  For a bounded linear operator $T$ on a complex Hilbert space $\mathscr H$, its Weyl spectrum is defined by
$$
\omega(T)=\bigcap_{K\in\mathcal K(\mathscr H)}\sigma(T+K),
$$
where $\mathcal K(\mathscr H)$ denotes the collection of compact operators on $\mathscr H$.  In \cite{S}, Schechter established an equivalent formulation of the Weyl spectrum, showing that
\begin{equation}\label{weyl}
\omega(T)=\sigma_{\mathrm e}(T)\cup
\left\{\lambda\in\mathbb C\backslash\sigma_{\mathrm e}(T):\mathrm{index}(T-\lambda I)\ne0\right\},
\end{equation}
	where $\sigma_{\mathrm{e}}(T)$ denotes the essential spectrum of $T$, $\operatorname{index}(T - \lambda I)$ stands for the Fredholm index of the operator $T-\lambda I$, and $I$ is the identity operator on $\mathscr H$.

For Toeplitz operators on the Hardy space, Coburn's theorem \cite[Corollary 7.25]{Douglas} implies that every Fredholm Toeplitz operator with index zero is invertible.
Lee \cite{Lee2014} proved the analogous result on the Dirichlet space $\mathcal D$ for Toeplitz operators with symbols in $L^{1,\infty}$ and showed that the spectrum coincides with the Weyl spectrum. Here, $L^{1, \infty}$ denotes the space of functions $\varphi$ for which $\varphi$, $\frac{\partial\varphi}{\partial z}$ and $\frac{\partial\varphi}{\partial\overline z}$ are all essentially bounded on $\mathbb D$.
In the present paper, we establish a version of Coburn's theorem for Toeplitz operators with harmonic symbols on the Dirichlet space $\mathcal D$ without assuming boundedness of the derivatives of the symbols.

\begin{thm}\label{thm:weyl}
Let $\varphi=f+\overline{g}$ with $f\in \mathcal D$ and $g\in L_a^2$, and suppose that $T_\varphi$ is a bounded Toeplitz operator on the Dirichlet space $\mathcal D$.  If $T_\varphi-\lambda I$ is a Fredholm operator, then it is invertible if and only if
$$
\operatorname{index}(T_\varphi-\lambda I)=0,
$$
where $I$ is the identity operator on $\mathcal D$. As a consequence, we have
$$
\sigma(T_\varphi)=\omega(T_\varphi).
$$
\end{thm}
The proof of Theorem \ref{thm:weyl} will be presented in Section \ref{sec:proof of M2}, where we represent $T_\varphi$
as  the restriction to  an invariant subspace of a  Toeplitz
operator on the Hardy space and use the properties of kernels of Toeplitz operators on the Hardy space $H^2$.

\section{Proof of Theorem \ref{thm:weyl}}\label{sec:proof of M2}

Since  the proof of Theorem \ref{thm:weyl} is relatively easier, we give its proof in this section.
Let $\varphi=f+\overline{g}$, $f\in \mathcal D$ and $g\in L_a^2$. Let us
 begin by relating the Toeplitz operator $T_\varphi$ to a Toeplitz operator on the Hardy space. Let
$$
X=\left\{u(z)=\sum_{n=0}^{\infty}b_nz^n:\sum_{n=0}^{\infty}(n+1)|b_n|^2<\infty\right\}
$$
and let
$$
\|u\|_X^2=\sum_{n=0}^{\infty}(n+1)|b_n|^2=\|u\|_{H^2}^2+\|u'\|_{L^2_a}^2,
$$
where  the last equality follows from  \eqref{norm-Hardy} and \eqref{norm-Bergman}. Then $X$ is a linear subspace of $H^2$, since
$$
\|u\|_{H^2}\leqslant \|u\|_X, \qquad u\in X.
$$
Since Taylor polynomials converge in the respective norms of $X$ and $H^2$, the set of analytic polynomials is dense in both spaces. Consequently, $X$ is dense in $H^2$.
Define $U:X\to\mathcal D$ by
$$
(Uu)(z)=zu(z), \ \ \ \ z\in \mathbb D.
$$
Then we have
$$
\|Uu\|_{\mathcal D}^2=\sum_{n=0}^{\infty}(n+1)|b_n|^2=\|u\|_X^2.
$$
For every $h\in\mathcal D$, the function $\frac{h}{z}$ (with the removable singularity at $0$ removed) belongs to $X$ and satisfies $U\bigl(\frac{h}{z}\bigr)=h$.
Thus, $U$ is unitary and
$$
U^{-1}h=\frac{h}{z}.
$$

Let \(\mathbb T_\eta\) denote the Toeplitz operator with symbol \(\eta\) on the Hardy space \(H^2\). If \(\mathbb T_\eta\) maps $X$ boundedly into itself, we denote its restriction to \(X\) by \(\mathbb T_\eta|_X\). In particular, the inverse, spectrum, and Fredholm index of this restriction are computed with respect to the space \(X\).

\begin{lem}\label{Bergman-Dirichlet eq}
Let $\varphi=f+\overline{g}$, $f\in \mathcal D$ and $g\in L_a^2$. If $T_\varphi$ is bounded on $\mathcal D$, then the Toeplitz operator
$\mathbb T_{\varphi^*}$ maps $X$ boundedly into itself, and
\begin{equation}\label{unitary equivalent}
U^{-1}T_{\varphi}U=\mathbb T_{\varphi^*}|_X.
\end{equation}
Here, $\varphi^*$ denotes the radial limit of $\varphi$ and $\mathbb T_{\varphi^*}$ is the Toeplitz operator with symbol $\varphi^*$ on the Hardy space $H^2$.
\end{lem}

\begin{proof}
Since $\varphi$ is bounded and harmonic, the function $\varphi^*$ belongs to
$L^\infty(\partial \mathbb  D)$. Thus, we conclude that $\mathbb T_{\varphi^*}$ is bounded on $H^2$.

Recall that $\mathcal P$ and $\mathcal P_0$ denote the sets of all analytic polynomials and of all analytic polynomials without constant term, respectively.
First, let $u\in \mathcal P$. Since $Uu=zu\in\mathcal P_0$,
$$
\frac{\partial(\varphi Uu)}{\partial w}
=
f'(w)wu(w)+\varphi(w)\bigl[u(w)+wu'(w)\bigr]
\in L^2(\mathbb D).
$$
For each fixed $z\in\mathbb D$, we have by the dominated convergence theorem that
$$
T_\varphi Uu(z)
=\lim_{r\rightarrow1^-}\int_{r\mathbb D}\frac{\partial(\varphi(w)wu(w))}{\partial w}\frac{z}{1-z\overline w}\,dA(w).
$$
Since
$$
\frac{\partial}{\partial w}\Big(\frac{z}{1-z\overline w}\Big)=0,
$$
Green's formula yields
$$
\int_{r\mathbb D}
\frac{\partial(\varphi(w)wu(w))}{\partial w}
\frac{z}{1-z\overline w}\,dA(w)
=
\frac{r^2z}{2\pi}\int_0^{2\pi}\frac{\varphi(re^{\mathrm it})u(re^{\mathrm it})}{1-rze^{-\mathrm it}}\,dt.
$$
Using the dominated convergence theorem again gives
$$
T_\varphi Uu(z)
=\frac{z}{2\pi}\int_0^{2\pi}\frac{\varphi^*(e^{\mathrm it})u(e^{\mathrm it})}{1-ze^{-\mathrm it}}\,dt
=z\bigl(\mathbb T_{\varphi^*}u\bigr)(z), \ \ \ \  z\in \mathbb D.
$$
Since $T_\varphi Uu\in\mathcal D$ and $U:X\rightarrow\mathcal D$
is unitary, we have  that $\mathbb T_{\varphi^*}u\in X$ and
$$
U^{-1}T_\varphi Uu=\mathbb T_{\varphi^*}u,\qquad u\in\mathcal P.
$$

Now, let $u\in X$ and choose $\{u_n\}_{n=1}^\infty\subset \mathcal P$ such that $u_n\rightarrow u\ (n\rightarrow \infty)$ in $X$. The boundedness of $T_\varphi$ gives
$$
U^{-1}T_\varphi Uu_n\rightarrow U^{-1}T_\varphi Uu \   \ (n\rightarrow \infty)\quad\text{in }X,
$$
and hence also in $H^2$, because $\|\cdot\|_{H^2}\leqslant\|\cdot\|_X$. On the other hand, $u_n\rightarrow u$ in $H^2$, so
$$
\mathbb T_{\varphi^*}u_n \rightarrow\mathbb T_{\varphi^*}u\ \  (n\rightarrow \infty) \quad\text{in }H^2.
$$
Therefore, we have
$$
\mathbb T_{\varphi^*}u=U^{-1}T_\varphi Uu\in X.
$$
Moreover,
$$
\|\mathbb T_{\varphi^*}u\|_X
=\|T_\varphi Uu\|_{\mathcal D}\leqslant\|T_\varphi\|\,\|u\|_X.
$$
This implies that $\mathbb T_{\varphi^*}$ maps $X$ boundedly into itself,
and \eqref{unitary equivalent} follows.
\end{proof}

In 2004, Vukoti\'c \cite{Vukotic2004} proved that the range of a nonzero Toeplitz operator on the Hardy space with nontrivial kernel contains every
analytic polynomial. We shall use the following more explicit form, which identifies preimages of these polynomials. We include its proof to explain why the conclusion also applies to the restriction to $X$.

\begin{lem}\label{polynomial}
Let $\eta\in L^\infty(\partial\D)$ be nonzero. Suppose $u\in H^2\backslash\{0\}$ satisfies $\mathbb T_\eta u=0$. Then, for every analytic polynomial $p$, there exists an analytic polynomial $q$ such that
$$
\mathbb T_\eta(qu)=p.
$$
\end{lem}

\begin{proof}
For every $u\in H^2$, comparison of Fourier coefficients gives
\begin{equation}\label{commutator}
\mathbb T_\eta(zu)
=z\mathbb T_\eta u+\bigl(\mathbb T_\eta(zu)\bigr)(0).
\end{equation}

We first show that $\mathbb T_\eta(z^m u)\ne0$ for some integer $m\geqslant1$. Otherwise, we   would have
$$
\mathbb T_\eta(z^n u)=0,\qquad n\geqslant0.
$$
The condition $\mathbb T_\eta u=0$ implies that all nonnegative Fourier coefficients of $\eta u$ vanish. For $n\geqslant1$, evaluation at zero gives
$$
0=\bigl(\mathbb T_\eta(z^n u)\bigr)(0)=\int_{\partial\D}\eta(\zeta)u(\zeta)\zeta^n\,dm(\zeta).
$$
Thus all negative Fourier coefficients of $\eta u$ also vanish. Since $\eta u\in L^2(\partial \D)$, we obtain $\eta u=0$ a.e. on $\partial \D$.
The boundary values of the nonzero function $u\in H^2$ are nonzero a.e., so $\eta=0$ a.e. This contradicts the assumption on $\eta$.

Choose the smallest integer $m\geqslant1$ such that $\mathbb T_\eta(z^m u)\ne0$. Then $\mathbb T_\eta(z^{m-1}u)=0$, and \eqref{commutator} gives
$$
\mathbb T_\eta(z^m u)
=z\mathbb T_\eta(z^{m-1}u)+\bigl(\mathbb T_\eta(z^m u)\bigr)(0)
=\bigl(\mathbb T_\eta(z^m u)\bigr)(0).
$$
Therefore $\mathbb T_\eta(z^m u)$ is a nonzero constant, which we denote by $c$. Taking $q_0(z)=\frac{z^m}{c}$, we have $\mathbb T_\eta(q_0u)=1$.

Now we are going to construct a polynomial $q_k$ satisfying $\mathbb T_\eta(q_ku)=z^k$ for every integer $k\geqslant0$ by induction.
Suppose that $q_k$ has been constructed. Applying \eqref{commutator} to $q_ku\in H^2$, we obtain
$$
\mathbb T_\eta(zq_ku)=z\mathbb T_\eta(q_ku)+\bigl(\mathbb T_\eta(zq_ku)\bigr)(0)=z^{k+1}+\bigl(\mathbb T_\eta(zq_ku)\bigr)(0).
$$
Define $q_{k+1}$ as follows:
$$
q_{k+1}(z) =zq_k(z)-\bigl(\mathbb T_\eta(zq_ku)\bigr)(0)\,q_0(z).
$$
Since $\mathbb T_\eta(q_0u)=1$, we find that
$$
\begin{aligned}
\mathbb T_\eta(q_{k+1}u)=\mathbb T_\eta(zq_ku)-\bigl(\mathbb T_\eta(zq_ku)\bigr)(0)\mathbb T_\eta(q_0u)=z^{k+1}.
\end{aligned}
$$
This completes the induction.

Finally, for an analytic polynomial $p(z)=\sum\limits_{k=0}^{N}b_kz^k$, take $q(z)=\sum\limits_{k=0}^{N}b_kq_k(z)$. Then
$$
\mathbb T_\eta(qu)
=\sum_{k=0}^{N}b_k\mathbb T_\eta(q_ku)
=\sum_{k=0}^{N}b_kz^k
=p,
$$
to finish the proof of the lemma.
\end{proof}

Applying  Lemma \ref{polynomial} to the function space $X$ gives the following proposition.

\begin{prop}\label{coburn thm}
Let $\eta\in L^\infty(\partial\D)$ be nonzero. Suppose that $\mathbb T_\eta(X)\subseteq X$ and that $\mathbb T_\eta|_X$ is bounded on $X$.
If
$$
\ker(\mathbb T_\eta|_X)\ne\{0\},
$$
then $\operatorname{ran}(\mathbb T_\eta|_X)$ contains every analytic polynomial and is dense in $X$. Consequently, if $\mathbb T_\eta|_X$ is a Fredholm operator of index zero, then it is invertible on $X$.
\end{prop}

\begin{proof}
Choose a nonzero function
$$
u\in\ker(\mathbb T_\eta|_X).
$$
Since $X\subset H^2$, we may apply Lemma \ref{polynomial}. Given any analytic polynomial $p$, there exists an analytic polynomial $q$ such that
$$
\mathbb T_\eta(qu)=p.
$$
Since $zu\in X$ whenever $u\in X$, repeated multiplication by $z$ shows that $qu\in X$ for every polynomial $q$. Hence
$$
p=(\mathbb T_\eta|_X)(qu) \in\operatorname{ran}(\mathbb T_\eta|_X).
$$
The range thus contains every analytic polynomial. Since analytic polynomials are dense in $X$, the range is dense in $X$.

Suppose now that $\mathbb T_\eta|_X$ is a Fredholm operator of index zero. If its kernel were nontrivial, the preceding argument would give a dense range. A Fredholm operator has closed range, so in this case
$$
\operatorname{ran}(\mathbb T_\eta|_X)=X.
$$
Consequently,
$$
\operatorname{index}(\mathbb T_\eta|_X)=\dim\ker(\mathbb T_\eta|_X)>0,
$$
contrary to the assumption. Therefore
$$
\ker(\mathbb T_\eta|_X)=\{0\}.
$$
Since $\mathbb T_\eta|_X$ is injective and has Fredholm index zero, we have
$$
0
=\operatorname{index}(\mathbb T_\eta|_X)
=\dim\ker(\mathbb T_\eta|_X)
-\dim\ker\bigl((\mathbb T_\eta|_X)^*\bigr)
=-\dim\ker\bigl((\mathbb T_\eta|_X)^*\bigr).
$$
Thus
$$
\bigl[\operatorname{ran}(\mathbb T_\eta|_X)\bigr]^\perp=\ker\bigl((\mathbb T_\eta|_X)^*\bigr)=\{0\}.
$$
Hence $\mathbb T_\eta|_X$ is surjective. This implies that $\mathbb T_\eta|_X$ is invertible on $X$.
\end{proof}

Now we are ready to prove Theorem \ref{thm:weyl}.

\begin{proof}[\textbf{Proof of Theorem \ref{thm:weyl}}]
Suppose that $T_\varphi-\lambda I$ is a Fredholm operator of index zero, where $I$ stands for the identity operator on $\mathcal D$. Recall that Lemma \ref{Bergman-Dirichlet eq} gives the unitary equivalence
$$
U^{-1}(T_\varphi-\lambda I)U=\mathbb T_{(\varphi^*-\lambda)}|_X.
$$
Thus $\mathbb T_{(\varphi^*-\lambda)}|_X$ is a Fredholm operator of index zero. By Proposition \ref{coburn thm}, $\mathbb T_{(\varphi^*-\lambda)}|_X$ is invertible. The  above unitary equivalence then gives the invertibility of $T_\varphi-\lambda I$.

 Finally, using the definition of the Weyl spectrum  given in \eqref{weyl}, we conclude  that
$$\sigma(T_\varphi)=\omega(T_\varphi).$$
This completes the proof of Theorem~\ref{thm:weyl}.
\end{proof}

\section{Proof of Theorem \ref{thm:main}}\label{sec:connectedness}

The proof of the connectedness of the spectra of Toeplitz operators on the Dirichlet space $\mathcal D$ requires several properties of Toeplitz operators on the Hardy space  and their restrictions to $X$. To complete the proof of Theorem \ref{thm:main}, we begin with the following lemma. The following division property is known, see \cite{ARR98}. We include a proof here for completeness.

\begin{lem}\label{division}
If $u\in X$, $a\in\mathbb D$ and $u(a)=0$, then
\begin{equation}\label{division equ}
\frac{u}{z-a}\in X.
\end{equation}
Moreover, $\frac{u}{z-a}\in X$ if $|a|>1$. The same conclusions hold with
$X$ replaced by $H^2$.
\end{lem}

\begin{proof}
Let $u_0(z)=\sum\limits_{n=0}^{N}b_n z^n$ be any analytic polynomial, and let $|a|<1$. Then we have
$$
\frac{u_0(z)-u_0(a)}{z-a}
=
\sum_{j=0}^{N-1}a^j
\sum_{n=0}^{N-j-1}b_{n+j+1}z^n.
$$
For $0\leqslant j\leqslant N-1$,
$$
\left\|\sum_{n=0}^{N-j-1}b_{n+j+1}z^n\right\|_X^2
=\sum_{n=0}^{N-j-1}(n+1)|b_{n+j+1}|^2
\leqslant\|u_{0}\|_X^2.
$$
It follows that
$$
\left\|\frac{u_{0}-u_{0}(a)}{z-a}\right\|_X
\leqslant\frac{\|u_{0}\|_X}{1-|a|}.
$$
 Choose a sequence of  polynomials $\{u_{0,n}\}_{n=1}^\infty$  such that
$$
\|u_{0,n}-u\|_X\rightarrow0\qquad(n\rightarrow\infty).
$$

Applying the above estimate established for polynomials to
$u_{0,n}-u_{0,m}$, we obtain
$$
\left\|\frac{u_{0,n}(z)-u_{0,n}(a)}{z-a}-\frac{u_{0,m}(z)-u_{0,m}(a)}{z-a}\right\|_X\leqslant\frac{1}{1-|a|}
\|u_{0,n}-u_{0,m}\|_X\rightarrow 0
$$
as $n, m\to\infty$.
Thus these difference quotients form a Cauchy sequence in $X$.
Since $X$ is complete, the sequence $\big\{\frac{u_{0,n}(z)-u_{0,n}(a)}{z-a}\big\}_{n=1}^\infty$ converges in $X$.
Since $u\in X$, we have
$$
|u(z)|\leqslant\frac{\|u\|_{H^2}}{\sqrt{1-|z|^2}}\leqslant\frac{\|u\|_X}{\sqrt{1-|z|^2}}, \ \ \ \ z\in \mathbb D.
$$
It follows that convergence in $X$ implies pointwise convergence in $\mathbb D$. This gives that
$$
\frac{u_{0,n}(z)-u_{0,n}(a)}{z-a}\rightarrow\frac{u(z)-u(a)}{z-a}\qquad (n\to\infty)
$$
for every $z\ne a$.
Therefore, the limit in $X$ is the analytic function
$\frac{u(z)-u(a)}{z-a}$, with value $u'(a)$ at $a$. Since $u(a)=0$,  we get  \eqref{division equ}.

If $|a|>1$, then we have
$$\left\|\frac{u}{z-a}\right\|_{H^2}\leqslant \frac{\|u\|_{H^2}}{|a|-1}$$
and
$$\left\|\Big(\frac{u}{z-a}\Big)'\right\|_{L_a^2}\leqslant \frac{\|u'\|_{L_a^2}}{|a|-1}+\frac{\|u\|_{L_a^2}}{(|a|-1)^2}\leqslant \frac{\|u'\|_{L_a^2}}{|a|-1}+\frac{\|u\|_{H^2}}{(|a|-1)^2}.$$
It follows that
$$\left\|\frac{u}{z-a}\right\|_X^2=\left\|\frac{u}{z-a}\right\|_{H^2}^2+\left\|\Big(\frac{u}{z-a}\Big)'\right\|_{L^2_a}^2<\infty,$$
which gives that $\frac{u}{z-a}\in X$ if $|a|>1$.

It is clear that the same conclusions hold for the Hardy space $H^2$. This completes the proof of Lemma \ref{division}.
\end{proof}

The next lemma gives some useful properties of invertible Toeplitz operators on the spaces $H^2$ and $X$.

\begin{lem}\label{nozero}
Let $\eta\in L^\infty(\partial \D)$. If $\mathbb T_\eta$ is invertible on $H^2$, then $\mathbb T_\eta^{-1}1$ has no zeros in $\mathbb D$. If $\mathbb T_\eta$ maps $X$ boundedly into itself and its restriction is invertible on $X$, then $(\mathbb T_\eta|_X)^{-1}1$ has no zeros in $\mathbb D$.
\end{lem}

\begin{proof}
Suppose first that $\mathbb T_\eta$ is invertible on $H^2$, and let
$$
f=\mathbb T_\eta^{-1}1.
$$
Then $f\in H^2$ and $\mathbb T_\eta f=1$. Assume that $f(a)=0$ for some $a\in\mathbb D$. By Lemma \ref{division}, the function
$$
u(z)=\frac{f(z)}{z-a}
$$
belongs to $H^2$. Since $f=(z-a)u$, we have by \eqref{commutator} that
$$
\begin{aligned}
1
&=(\mathbb T_\eta f)(z)\\
&=(\mathbb T_\eta(zu))(z)-a(\mathbb T_\eta u)(z)\\
&=(z-a)(\mathbb T_\eta u)(z)
  +\bigl(\mathbb T_\eta(zu)\bigr)(0),
\qquad z\in\mathbb D.
\end{aligned}
$$
Setting $z=a$, we obtain
$$
\bigl(\mathbb T_\eta(zu)\bigr)(0)=1.
$$
Substituting this value into the preceding identity yields
$$
(z-a)(\mathbb T_\eta u)(z)=0,
\qquad z\in\mathbb D.
$$
Thus $(\mathbb T_\eta u)(z)=0$ for $z\ne a$. Since $\mathbb T_\eta u$ is analytic on $\mathbb D$, we deduce that $\mathbb T_\eta u=0$.
The invertibility of $\mathbb T_\eta$ on $H^2$  gives $u=0$, and consequently $f=(z-a)u=0$. This contradicts $\mathbb T_\eta f=1$. Therefore $\mathbb T_\eta^{-1}1$ has no zeros in $\mathbb D$.

Suppose next that $\mathbb T_\eta|_X$ is invertible on $X$, and let $f=(\mathbb T_\eta|_X)^{-1}1$. If $f(a)=0$ for some $a\in\mathbb D$, then Lemma \ref{division} gives
$$
u=\frac{f}{z-a}\in X.
$$
Since $X\subset H^2$, using the same computation as the one used in the case of $H^2$ yields $\mathbb T_\eta u=0$. Thus $(\mathbb T_\eta|_X)u=0$, and so $u=0$. Consequently, we have $f=0$, which contradicts  $\mathbb T_\eta f=1$. Therefore, $(\mathbb T_\eta|_X)^{-1}1$ has no zeros in $\mathbb D$.
\end{proof}

We next show that the idempotent operator defined by a contour integral of the resolvent of $\mathbb T_\eta|_{X}$ is determined by its action on $1$ whenever that action is either $0$ or $1$.

\begin{lem}\label{Q}
Let $\eta\in L^\infty(\partial \D)$, and suppose that $\mathbb T_\eta$ maps $X$ boundedly into itself. Let $\Gamma$ be a positively oriented, piecewise smooth
simple closed curve contained in the resolvent set of $\mathbb T_\eta|_X$, and define
$$
Q=\frac{1}{2\pi \mathrm i}\int_\Gamma\bigl(\lambda I-\mathbb T_\eta|_X\bigr)^{-1}\,d\lambda.
$$
Then $Q$ is  bounded on $X$ and $Q^2=Q$.
Moreover, $Q1=0$ implies $Q=0$, and $Q1=1$ implies $Q=I$.
\end{lem}

\begin{proof}
Since $\Gamma$ is compact and lies in the resolvent set of $\mathbb T_\eta|_X$, we have
$$
\|Q\|\leqslant\frac{|\Gamma|}{2\pi}\max_{\lambda\in\Gamma}\left\|\bigl(\lambda I-\mathbb T_\eta|_X\bigr)^{-1}\right\|<\infty,
$$
where $|\Gamma|$ denotes the length of $\Gamma$. Thus $Q$ is bounded on $X$.

That $Q^2=Q$ follows from the Riesz-Dunford functional calculus (\cite{Conway}). For completeness, we give a direct proof below.
Choose positively oriented, piecewise smooth simple closed curves $\Gamma_1$ and $\Gamma_2$ sufficiently close to $\Gamma$, with $\Gamma_1$ outside and $\Gamma_2$ inside, so that the closed region between them lies in the resolvent set. Since the resolvent $(\lambda I-\mathbb T_{\eta}|_X)^{-1}$ is holomorphic in $\lambda$ on a neighborhood of the closed region between $\Gamma_1$ and $\Gamma_2$, Cauchy's theorem yields
$$
Q
=\frac{1}{2\pi \mathrm i}
\int_{\Gamma_1}
\bigl(\lambda I-\mathbb T_\eta|_X\bigr)^{-1}\,d\lambda=\frac{1}{2\pi \mathrm i}
\int_{\Gamma_2}
\bigl(\mu I-\mathbb T_\eta|_X\bigr)^{-1}\,d\mu.
$$
For $\lambda\in\Gamma_1$ and $\mu\in\Gamma_2$, the
resolvent identity gives
$$
\begin{aligned}
&\bigl(\mu I-\mathbb T_\eta|_X\bigr)^{-1}
-\bigl(\lambda I-\mathbb T_\eta|_X\bigr)^{-1}\\
&=
\bigl(\lambda I-\mathbb T_\eta|_X\bigr)^{-1}
\Bigl[
\bigl(\lambda I-\mathbb T_\eta|_X\bigr)
-\bigl(\mu I-\mathbb T_\eta|_X\bigr)
\Bigr]
\bigl(\mu I-\mathbb T_\eta|_X\bigr)^{-1}\\
&=
(\lambda-\mu)
\bigl(\lambda I-\mathbb T_\eta|_X\bigr)^{-1}
\bigl(\mu I-\mathbb T_\eta|_X\bigr)^{-1}.
\end{aligned}
$$
Multiplying the two integral representations of $Q$,
we obtain
$$
Q^2
=\frac{1}{(2\pi \mathrm i)^2}\int_{\Gamma_1}\int_{\Gamma_2}\frac{\bigl(\mu I-\mathbb T_\eta|_X\bigr)^{-1}}{\lambda-\mu}\,d\mu\,d\lambda-\frac{1}{(2\pi \mathrm i)^2}\int_{\Gamma_1}\int_{\Gamma_2}\frac{\bigl(\lambda I-\mathbb T_\eta|_X\bigr)^{-1}}{\lambda-\mu}\,d\mu\,d\lambda.
$$
The integrands are continuous on the product of the two disjoint compact curves, so we may interchange the order of integration. Since every $\mu\in\Gamma_2$ lies inside $\Gamma_1$,
$$
\int_{\Gamma_1}\frac{1}{\lambda-\mu}\,d\lambda=2\pi \mathrm i.
$$
It follows that
$$
\frac{1}{(2\pi \mathrm i)^2}\int_{\Gamma_1}\int_{\Gamma_2}\frac{\bigl(\mu I-\mathbb T_\eta|_X\bigr)^{-1}}{\lambda-\mu}\,d\mu\,d\lambda=Q.
$$
For each fixed $\lambda\in\Gamma_1$, the function $\frac{1}{\lambda-\mu}$ is analytic in $\mu$ on a neighborhood of $\Gamma_2$ and its interior. Thus, we have
$$
\int_{\Gamma_2}\frac{1}{\lambda-\mu}\,d\mu=0,
$$
to obtain
$$
\frac{1}{(2\pi \mathrm i)^2}\int_{\Gamma_1}\int_{\Gamma_2}\frac{\bigl(\lambda I-\mathbb T_\eta|_X\bigr)^{-1}}{\lambda-\mu}\,d\mu\,d\lambda=0.
$$
Therefore, we get that
$Q^2=Q$.

Finally, since $\mathbb T_\eta|_X$ commutes with $\lambda I-\mathbb T_\eta|_X$ and its inverse, we have
$$
Q(\mathbb T_\eta|_X)=(\mathbb T_\eta|_X)Q.
$$
Suppose first that $Q1=0$. Since $\mathbb T_\eta$ maps $X$ boundedly into itself, we have  by \eqref{commutator} that
$$
\bigl[(\mathbb T_\eta|_X)(\mathbb T_z|_X)-(\mathbb T_z|_X)(\mathbb T_\eta|_X)\bigr]u=\bigl(\mathbb T_\eta(zu)\bigr)(0)\,1, \ \ \ \ u\in X.
$$
Applying $Q$ and using $Q1=0$, we obtain
$$
Q(\mathbb T_\eta|_X)(\mathbb T_z|_X)=Q(\mathbb T_z|_X)(\mathbb T_\eta|_X).
$$
Since $Q$ commutes with $\mathbb T_\eta|_X$, this becomes
$$
(\mathbb T_\eta|_X)Q(\mathbb T_z|_X)=Q(\mathbb T_z|_X)(\mathbb T_\eta|_X).
$$
Thus,  $Q(\mathbb T_z|_X)$ commutes
with $\mathbb T_\eta|_X$. This implies that $Q(\mathbb T_z|_X)$ also commutes with $Q$. Hence, we have
$$
Q(\mathbb T_z|_X)Q=Q^2(\mathbb T_z|_X)=Q(\mathbb T_z|_X).
$$

If $u\in\ker (Q)$, then
$$
Q(zu)=Q(\mathbb T_z|_X)u=Q(\mathbb T_z|_X)Qu=0.
$$
Therefore $zu\in\ker(Q)$ whenever $u\in\ker (Q)$. Since $Q1=0$, repeated multiplication by $z$ gives
$$
\{1,z,z^2,\cdots\}\subseteq\ker (Q).
$$
This implies that $\ker (Q)$ contains every analytic polynomial.
Since the kernel of  $Q$ is closed in $X$ and $\mathcal P$ is dense in $X$, we find that $\ker (Q)=X$, so $Q=0$.

Suppose now that $Q1=1$. Then
$$
(I-Q)1=0,\qquad(I-Q)^2=I-Q,
$$
and $I-Q$ commutes with $\mathbb T_\eta|_X$. Furthermore, every bounded operator commuting with $\mathbb T_\eta|_X$ commutes with $Q$, and hence with $I-Q$.
Thus, applying the argument with $I-Q$ in place of $Q$, we obtain $I-Q=0$. Therefore, $Q=I$.
\end{proof}

The following lemma is a consequence of the classical theory of Toeplitz operators on the Hardy space. For background on Wiener-Hopf factorization and Fredholm Toeplitz operators, see Section 5 of  \cite{Camara2017}. A related description of finite-dimensional Toeplitz kernels in the half-plane setting appears in Section 2 of \cite{CP}. For the particular choice of functions needed below, we provide a direct proof in the disk setting.

\begin{lem}\label{kernel}
Let $\eta\in L^\infty(\partial \D)$, and suppose that $\mathbb T_\eta$ is a Fredholm operator on $H^2$ with index $m\geqslant0$. Then $\mathbb T_{z^m\eta}$ is invertible on $H^2$, and $v=\mathbb T_{z^m\eta}^{-1}1$ has no zeros in $\mathbb D$. If $m\geqslant1$, then
\begin{equation}\label{kernel-hardy}
\ker(\mathbb T_\eta)
=\left\{vq:q\text{ is a polynomial of degree at most }m-1\right\}.
\end{equation}
If $m=0$, then $\ker(\mathbb T_\eta)=\{0\}$.
\end{lem}

\begin{proof}
Note that $\mathbb T_{z^m}$ is a  Fredholm  operator with index $-m$. Since $z^m$ is analytic,
$$
\mathbb T_{z^m\eta}=\mathbb T_\eta\mathbb T_{z^m}.
$$
Observe that the above product is  a  Fredholm operator and
$$
\operatorname{index}(\mathbb T_{z^m\eta})=\operatorname{index}(\mathbb T_\eta)+\operatorname{index}(\mathbb T_{z^m})=m-m=0.
$$
Then Coburn's theorem \cite[Corollary~7.25]{Douglas} implies
$\mathbb T_{z^m\eta}$ is invertible on $H^2$. According to
Lemma \ref{nozero},
$v=\mathbb T_{z^m\eta}^{-1}1$ has no zeros in $\mathbb D$.

If $m=0$, this already proves that $\mathbb T_\eta$ is invertible and has trivial kernel. Suppose that $m\geqslant1$. By the definition of $v$,
$$
\mathbb P(z^m\eta v)=1.
$$
Consequently, $z^m\eta v$ can be written as
$$
z^m\eta v=1+\sum_{n=1}^{\infty}b_nz^{-n},
$$
where the series converges in $L^2(\partial \D)$.
For $0\leqslant j\leqslant m-1$, multiplication by $z^{j-m}$
gives
$$
\eta z^jv=z^{j-m}+\sum_{n=1}^{\infty}b_nz^{j-m-n}.
$$
Therefore,
$$
\mathbb T_\eta(z^jv)=0, \qquad 0\leqslant j\leqslant m-1,
$$
to obtain that
\begin{align}\label{kerm}
\operatorname{span}\{v,zv,\cdots,z^{m-1}v\}\subseteq\ker(\mathbb T_\eta).
\end{align}

Since $v$ is not identically zero, these $m$ functions are linearly independent. In particular, $\ker(\mathbb T_\eta)\neq \{0\}$. It follows from \cite[Proposition~7.24]{Douglas} that
$\ker(\mathbb T_\eta^*)=\{0\}$, so the range of $\mathbb T_\eta$ is dense in $H^2$. Thus $\mathbb T_\eta$ is surjective and
$$
\dim\ker(\mathbb T_\eta)=\operatorname{index}(\mathbb T_\eta)=m.
$$
Combining this with (\ref{kerm}) yields \eqref{kernel-hardy}. This finishes the proof.
\end{proof}

Let $\varphi=f+\overline{g}$ with $f\in \mathcal D$ and $g\in L_a^2$. Suppose  $T_\varphi$
is bounded on $\mathcal D$.
 Note that $f'\in L_a^2$. Also recall from Lemma \ref{Bergman-Dirichlet eq} that
$$
U^{-1}T_\varphi U=\mathbb T_{\varphi^*}|_X.
$$
Define
\begin{equation}\label{E}
E=\bigcap_{0<r<1}\mathrm{clos}[\varphi(\mathbb D\backslash r\mathbb D)].
\end{equation}
For each $r\in(0,1)$, the set $\mathrm{clos}[\varphi(\mathbb D\backslash r\mathbb D)]$ is nonempty, compact, and connected. These sets decrease as $r$ increases, so their intersection $E$ is also nonempty, compact, and
connected. Moreover, $\lambda\in E$ if and only if there exists a sequence $\{w_n\}_{n=1}^\infty \subseteq \mathbb D$ such that
$|w_n|\rightarrow1$ and $\varphi(w_n)\rightarrow\lambda$ as $n\rightarrow \infty$.
We first establish an estimate that will be used to prove $E\subseteq\sigma_{\mathrm e}(T_\varphi)$.

\begin{lem}\label{F norm}
Let $f$ be analytic on $\D$ and suppose that $f'\in L_a^2$. For $w\in\D$, define
\begin{equation}\label{Fw}
F_w(z)=\frac{(1-|w|^2)z}{1-\overline wz}.
\end{equation}
Then
$$
\|(f-f(w))F_w'+f'F_w\|_{L_a^2}\rightarrow0\ \  \hbox{as }|w|\to 1^-.
$$
\end{lem}

\begin{proof}
Consider the following M\"{o}bius map:
$$
\phi_w(z)=\frac{w-z}{1-\overline wz}, \ \ \ \ z, w\in \mathbb D.
$$
Since $\phi_w(0)=w$, $\phi_w\circ\phi_w(z)=z$, and
$F_w'=-\phi_w'$, the change of variables
$z=\phi_w(\zeta)$ gives
$$
\begin{aligned}
\bigl\|[f-f(w)]F_w'\bigr\|_{L_a^2}^2
&=\int_{\mathbb D}
|f(z)-f(w)|^2|\phi_w'(z)|^2\,dA(z)\\
&=\int_{\mathbb D}
|f(\phi_w(\zeta))-f(w)|^2\,dA(\zeta).
\end{aligned}
$$
For an analytic function
$v(z)=\sum\limits_{n=1}^{\infty}b_nz^n$
with $v'\in L_a^2$, we have
$$
\|v\|_{L_a^2}^2=\sum\limits_{n=1}^{\infty}\frac{|b_n|^2}{n+1}\leqslant\sum\limits_{n=1}^{\infty}n|b_n|^2=\|v'\|_{L_a^2}^2.
$$
Applying this inequality to $f\circ\phi_w-f(w)$,
which vanishes at zero, we obtain
\begin{equation}\label{f'norm}
\begin{aligned}
\bigl\|[f-f(w)]F_w'\bigr\|_{L_a^2}^2
&\leqslant
\int_{\mathbb D}
|f'(\phi_w(\zeta))|^2|\phi_w'(\zeta)|^2\,dA(\zeta)\\
&=\int_{\mathbb D}|f'(z)|^2\,dA(z)=\|f'\|^2_{L_a^2},
\qquad w\in\mathbb D.
\end{aligned}
\end{equation}

We first prove the desired convergence for an analytic
polynomial $f_0$. For each fixed $\zeta\in\mathbb D$,
$$
\phi_w(\zeta)-w
=-\frac{(1-|w|^2)\zeta}{1-\overline w\zeta}
\rightarrow0
\qquad (|w|\rightarrow 1^-).
$$
Since $f_0$ is uniformly continuous on $\overline{\mathbb D}$,
we have
$$
f_0(\phi_w(\zeta))-f_0(w)\rightarrow0 \ \ \ \ (|w|\rightarrow 1^-).
$$
Moreover,
$$
|f_0(\phi_w(\zeta))-f_0(w)|^2\leqslant4\|f_0\|_\infty^2.
$$
The dominated convergence theorem therefore gives
$$
\bigl\|(f_0-f_0(w))F_w'\bigr\|_{L_a^2}^2=\int_{\mathbb D}|f_0(\phi_w(\zeta))-f_0(w)|^2\,dA(\zeta)\rightarrow0
$$
as $|w|\rightarrow 1$.

For a general analytic function $f$ with $f'\in L_a^2$, fix $\varepsilon>0$ and choose an
analytic polynomial $f_0$ such that
$$
\|f'-f_0'\|_{L_a^2}<\varepsilon.
$$
Applying \eqref{f'norm} to $f-f_0$,
we obtain
$$
\begin{aligned}
\bigl\|(f-f(w))F_w'\bigr\|_{L_a^2}
&\leqslant\bigl\|[(f-f_0)-(f-f_0)(w)]F_w'\bigr\|_{L_a^2}+\bigl\|[f_0-f_0(w)]F_w'\bigr\|_{L_a^2}\\
&<\varepsilon+\bigl\|[f_0-f_0(w)]F_w'\bigr\|_{L_a^2},
\end{aligned}
$$
where the second term tends to zero as $|w|\rightarrow1$. Since $\varepsilon$ is arbitrary, we conclude that
$$
\bigl\|(f-f(w))F_w'\bigr\|_{L_a^2}\rightarrow0\qquad (|w|\rightarrow 1^-).
$$

It remains to estimate $f'F_w$. By the definition of $F_w$,
$$
|F_w(z)|
=\frac{(1-|w|^2)|z|}{|1-\overline wz|}\leqslant\frac{1-|w|^2}{1-|w|}
=1+|w|\leqslant2.
$$
Also, $F_w(z)\rightarrow0$ as $|w|\rightarrow1$ for each fixed $z\in\mathbb D$. Since $f'\in L_a^2$, the dominated convergence theorem gives
$$
\|f'F_w\|_{L_a^2}^2
=\int_{\mathbb D}|f'(z)|^2|F_w(z)|^2\,dA(z)
\rightarrow 0 \ \ \ \  (|w|\rightarrow 1^-).
$$
Thus
$$
\bigl\|(f-f(w))F_w'+f'F_w\bigr\|_{L_a^2}\leqslant\bigl\|(f-f(w))F_w'\bigr\|_{L_a^2}+\|f'F_w\|_{L_a^2}\rightarrow0
$$
as $|w|\rightarrow 1^-$,
which completes the proof.
\end{proof}

Based on the preceding lemma, we obtain the relation between the essential spectra of the Toeplitz operators $\mathbb{T}_{\varphi^*}$ and $T_{\varphi}$.

\begin{prop}\label{inclusion}
Let $\varphi=f+\overline{g}$ with $f\in \mathcal D$ and $g\in L_a^2$. Suppose  $T_\varphi$
is bounded on $\mathcal D$. Then the set
$$E=\bigcap_{0<r<1}\mathrm{clos}[\varphi(\mathbb D\backslash r\mathbb D)]$$
defined in \eqref{E} satisfies
$$
\sigma_{\mathrm e}(\mathbb T_{\varphi^*})=E\subseteq\sigma_{\mathrm e}(T_\varphi).
$$
\end{prop}

\begin{proof}
Let $f(z)=\sum\limits_{n=1}^\infty a_n z^n$. Since $f'\in L_a^2$, we have
$$
\sum\limits_{n=1}^{\infty}n|a_n|^2=\int_{\D}|f'(z)|^2\,dA(z)<\infty.
$$
Moreover,  $g\in H^2$, since $\varphi$ is bounded and $f\in \mathcal D\subset H^2$.

Now we consider the following Hankel operator with symbol $\overline{\varphi^*}$:
$$
\mathbb H_{\overline{\varphi^*}}u=(I-\mathbb P)(\overline{\varphi^*}u),\qquad u\in H^2.
$$
Set $f_N(z)=\sum\limits_{n=1}^{N}a_nz^n$. Then $\mathbb H_{\overline{f_N^*}}$ is of  finite rank. By the Cauchy--Schwarz inequality, we have
$$
\left\|\mathbb H_{\overline{\varphi^*}}-\mathbb H_{\overline{f_N^*}}\right\|^2
\leqslant\sum\limits_{n=N+1}^{\infty}n|a_n|^2\rightarrow0 \qquad (N\to\infty).
$$
Thus $\mathbb H_{\overline{\varphi^*}}$ is compact. By Hartman's theorem (see \cite{Douglas}), we obtain
$$
\overline{\varphi^*}\in H^\infty+C(\partial\D).
$$
Since $\overline \varphi$ is the Poisson extension of $\overline{\varphi^*}$, \cite[Theorem~3.4]{Eschmeier} gives
$$
\sigma_{\mathrm e}(\mathbb T_{\overline{\varphi^*}})=\bigcap_{0<r<1}\mathrm{clos}[\{\overline{\varphi(z)}:z\in\D\backslash r\D\}]=\{\overline\lambda:\lambda\in E\}.
$$
Thus, we conclude that
$$
\sigma_{\mathrm e}(\mathbb T_{\varphi^*})=E.
$$

It remains to prove $E\subseteq\sigma_{\mathrm e}(T_\varphi)$.
Let $F_w$ be the function defined by \eqref{Fw}. Since
$$
F_w(z)=(1-|w|^2)\sum\limits_{n=1}^{\infty}\overline w^{\,n-1}z^n,
$$
we have
$$
\|F_w\|_{\DD}^2=(1-|w|^2)^2\sum\limits_{n=1}^{\infty}n|w|^{2n-2}=1.
$$
For each fixed $n\geqslant1$,
$$
\left\langle F_w,\frac{z^n}{\sqrt n}\right\rangle_{\mathcal D}
=\sqrt n(1-|w|^2)\overline w^{\,n-1}\rightarrow0\qquad(|w|\rightarrow 1^-).
$$
Since $\mathcal P_0$ is dense  in $\mathcal D$ and $\|F_w\|_{\mathcal D}=1$, we have that $ \{F_w\}_{w\in \mathbb D}$ converge weakly to $0$  as $|w|\rightarrow1$.
For each fixed $w\in\D$, the functions $F_w$ and $F_w'$
are bounded. Since $f\in \mathcal D \subseteq L_a^2$
and $f'\in L_a^2$, we obtain
$$
(f F_w)'=f'F_w+f F_w'\in L_a^2.
$$
Also, $(f F_w)(0)=0$, so $f F_w\in\DD$.

We now compute $T_\varphi F_w$. For each fixed $w\in\mathbb D$, the reproducing property of $H^2$ gives
$$
\mathbb P\left(\frac{\overline{g^*}}{1-\overline wz}\right)=\frac{\overline{g(w)}}{1-\overline wz}.
$$
Since $\frac{f}{1-\overline wz}\in H^2$ and $\varphi^*=f^*+\overline{g^*}$, it follows that
$$
\mathbb P\left(\frac{\varphi^*}{1-\overline wz}\right)=\frac{f+\overline{g(w)}}{1-\overline wz}=\frac{f-f(w)+\varphi(w)}{1-\overline wz}.
$$
Using $U^{-1}T_\varphi U=\mathbb T_{\varphi ^*}|_X$ and
$$
U^{-1}F_w(z)=\frac{1-|w|^2}{1-\overline wz},
$$
we obtain
$$
T_\varphi F_w=\bigl[f-f(w)+\varphi(w)\bigr]F_w.
$$

Since $\varphi=f+\overline{g}$, we have
$$
\bigl[(T_\varphi-\varphi(w)I)F_w\bigr]'=(f-f(w))F_w'+f'F_w.
$$
Applying Lemma \ref{F norm} to $f$, we obtain
\begin{equation}\label{appro T F}
\begin{aligned}
\|(T_\varphi-\varphi(w)I)F_w\|_{\DD}&=\|(f-f(w))F_w'+f'F_w\|_{L_a^2}\rightarrow0\ \ \text{as}\ |w|\rightarrow 1^-.
\end{aligned}
\end{equation}

Let $\lambda\in E$. By the definition of $E$, there is
a sequence $\{w_n\}_{n=1}^\infty \subseteq \D$ such that
$|w_n|\rightarrow1$ and $\varphi(w_n)\rightarrow\lambda$ as $n\to\infty$.
Using \eqref{appro T F} and
$\|F_{w_n}\|_{\DD}=1$, we obtain
$$
\begin{aligned}
\|(T_\varphi-\lambda I)F_{w_n}\|_{\DD}
&\leqslant
\|(T_\varphi-\varphi(w_n)I)F_{w_n}\|_{\DD}
+|\varphi(w_n)-\lambda|\|F_{w_n}\|_{\DD}\\
&=\|(T_\varphi-\varphi(w_n)I)F_{w_n}\|_{\DD}
+|\varphi(w_n)-\lambda|\rightarrow0.
\end{aligned}
$$

Suppose that $T_\varphi-\lambda I$ is a Fredholm operator, and let $P_0$ be the orthogonal projection onto $\ker(T_\varphi-\lambda I)$. Since $T_{\varphi}-\lambda I$ has closed range, its restriction to $[\ker(T_\varphi-\lambda I)]^\perp$ has a bounded inverse onto its range. Hence, there is a constant $C>0$ such that
\begin{align*}
\begin{split}
\|(I-P_0)u\|_{\DD}&\leqslant C\|(T_\varphi-\lambda I)(I-P_0)u\|_{\DD}\\
&=C\|(T_\varphi-\lambda I)u-(T_\varphi-\lambda I)P_0u\|_{\DD}\\
&= C\|(T_\varphi-\lambda I)u\|_{\DD},
\qquad u\in\DD.
\end{split}
\end{align*}
Consequently,
\begin{equation}\label{u ineq}
\|u\|_{\DD}\leqslant C\|(T_\varphi-\lambda I)u\|_{\DD}+\|P_0u\|_{\DD},\qquad u\in\DD.
\end{equation}
Since $\ker(T_\varphi-\lambda I)$ is finite-dimensional, $P_0$ has finite rank. Therefore, the weak convergence of $\{F_{w_n}\}_{n=1}^\infty$ to $0$ in $\mathcal D$  implies
$$
\|P_0F_{w_n}\|_{\mathcal D}\rightarrow0
\ \ \ \ (n\rightarrow\infty).
$$
Taking $u=F_{w_n}$ in \eqref{u ineq} gives
$$
1=\|F_{w_n}\|_{\DD}\leqslant C\|(T_\varphi-\lambda I)F_{w_n}\|_{\DD}+\|P_0F_{w_n}\|_{\DD}\rightarrow 0 \ \ \ \ (n\rightarrow \infty),
$$
which is a contradiction. Thus $T_\varphi-\lambda I$ is not  a Fredholm  operator and $\lambda\in\sigma_{\mathrm e}(T_\varphi)$.
Since $\lambda\in E$ is arbitrary, the proof is complete.
\end{proof}

We now combine Proposition \ref{inclusion} with the preceding auxiliary results to prove that the spectrum of the bounded Toeplitz operator having symbol of form $f+\overline{g}$ on the Dirichlet space is connected, where $f\in \mathcal D$ and $g\in L_a^2$.

\begin{proof}[\textbf{Proof of Theorem~\ref{thm:main}}]

Let $\varphi=f+\overline{g}$ with $f\in \mathcal D$ and $g\in L_a^2$. Suppose that
$T_\varphi$ is bounded on the Dirichlet space $\mathcal D$.  By Lemma \ref{Bergman-Dirichlet eq}, the operators $T_\varphi$ and $\mathbb T_{\varphi^*}|_X$ are unitarily equivalent. Therefore, it
suffices to prove that $\sigma(\mathbb T_{\varphi^*}|_X)$ is connected.

Suppose, to the contrary, that $\sigma(\mathbb T_{\varphi^*}|_X)$ is disconnected.
Choose a positively oriented, piecewise smooth simple closed
curve $\Gamma$ in the resolvent set of $\mathbb T_{\varphi^*}|_X$ such that
$$
\Omega\cap\sigma(\mathbb T_{\varphi^*}|_X)\ne\varnothing \ \ \ \ \mathrm{and}\ \ \ \
(\mathbb C\backslash \mathrm{clos}~\Omega)
\cap\sigma(\mathbb T_{\varphi^*}|_X)\ne\varnothing,
$$
where $\Omega$ denotes the interior of $\Gamma$.
Define
$$
Q=\frac{1}{2\pi \mathrm i}\int_\Gamma
\bigl(\lambda I-\mathbb T_{\varphi^*}|_X\bigr)^{-1}\,d\lambda.
$$

By Lemma \ref{Q}, $Q$ is bounded on $X$ and $Q^2=Q$.
To see that $Q\neq 0$ and $Q\neq I$, we define a holomorphic function $\chi$
on $\mathbb C\backslash\Gamma$ by
$$
\chi(\lambda)=
\begin{cases}
1, & \lambda\in\Omega,\vspace{2mm}\\
0, & \lambda\in\mathbb C\backslash\mathrm{clos}~\Omega.
\end{cases}
$$
Consider the closed unital subalgebra of $B(X)$ (the Banach algebra of bounded linear operators on $X$) generated by $\mathbb T_{\varphi^*}|_X$ and all its resolvents.
This algebra is commutative, and the spectrum of $\mathbb T_{\varphi^*}|_X$ in it agrees with its operator spectrum. Then the Riesz functional calculus (see Page 206 of \cite{Conway} or Exercise 2.18 of \cite{Douglas}) gives
$$
Q=\chi(\mathbb T_{\varphi^*}|_X).
$$
Since $\sigma(\mathbb T_{\varphi^*}|_X)$ meets both $\Omega$ and $\mathbb C\backslash \mathrm{clos}~\Omega$, the spectral
mapping theorem implies that
the spectrum of $Q$ is $\{0, 1\}$. This implies that $Q\ne 0$ and $Q\neq I$.

According to Proposition \ref{inclusion}, we have
$$
E=\sigma_{\mathrm e}(\mathbb T_{\varphi^*})\subseteq \sigma_{\mathrm e}(T_\varphi)\subseteq \sigma(T_\varphi)
=\sigma(\mathbb T_{\varphi^*}|_X).
$$
Since $E$ is connected and disjoint from $\Gamma$, it lies
entirely inside or entirely outside $\Gamma$.

\textbf{Case 1. $E\subseteq\Omega$.}\mbox{}

$\mathbb T_{\varphi^*}-\lambda I$ is a Fredholm operator for every $\lambda$ in the exterior of $\Gamma$. Its index is constant there, because the exterior is connected. For sufficiently large $|\lambda|$, $\mathbb T_{\varphi^*}-\lambda I$ is invertible, so its Fredholm index is zero. By  Coburn's theorem \cite[Corollary~7.25]{Douglas}, $\mathbb T_{\varphi^*}-\lambda I$ is invertible on $\Gamma$ and throughout its exterior. Hence
$$
\sigma(\mathbb T_{\varphi^*})\subseteq\Omega.
$$

Choose $R>\|\mathbb T_{\varphi^*}\|$ sufficiently large that
$\mathrm {clos}~\Omega \subset\{\lambda\in\mathbb C:|\lambda|<R\}$.
Since $\sigma(\mathbb T_{\varphi^*})\subseteq\Omega$, the resolvent
is analytic in the region between $\Gamma$ and
the circle $|\lambda|=R$. Hence, Cauchy's theorem gives
$$
\frac{1}{2\pi \mathrm{i}}\int_\Gamma(\lambda I-\mathbb T_{\varphi^*})^{-1}u\,d\lambda
=\frac{1}{2\pi \mathrm{i}}\int_{|\lambda|=R}(\lambda I-\mathbb T_{\varphi^*})^{-1}u\,d\lambda
$$
for every $u\in H^2$.
On the circle $\{\lambda\in \mathbb C: |\lambda|=R\}$, the series
$$
\sum_{n=0}^{\infty}
\frac{\mathbb T_{\varphi^*}^{\,n}u}{\lambda^{n+1}}
$$
converges uniformly to $(\lambda I-\mathbb T_{\varphi^*})^{-1}u$ in  $H^2$.
Integrating term by term, we obtain
$$
\frac{1}{2\pi \mathrm{i}}\int_\Gamma(\lambda I-\mathbb T_{\varphi^*})^{-1}u\,d\lambda=
\sum_{n=0}^{\infty}
\mathbb T_{\varphi^*}^{\,n}u\Big(\frac{1}{2\pi \mathrm{i}}\int_{|\lambda|=R}\frac{d\lambda}{\lambda^{n+1}}\Big)=u,
$$
where the last equality follows because the scalar integral equals $1$ when $n=0$
and $0$ when $n\geqslant1$.
Since $u\in H^2$ is arbitrary, we have that
$$
\frac{1}{2\pi \mathrm i}\int_\Gamma(\lambda I-\mathbb T_{\varphi^*})^{-1}\,d\lambda
=I \quad\text{on }H^2.
$$

For $\lambda\in\Gamma$, the function
$$
\bigl(\lambda I-\mathbb T_{\varphi^*}|_X\bigr)^{-1}1
$$
belongs to $X\subseteq H^2$ and solves $(\lambda I-\mathbb T_{\varphi^*})f=1$. The uniqueness of this solution in $H^2$ gives
$$
\bigl(\lambda I-\mathbb T_{\varphi^*}|_X\bigr)^{-1}1=(\lambda I-\mathbb T_{\varphi^*})^{-1}1.
$$
Since the inclusion of $X$ into $H^2$ is continuous, integration over $\Gamma$ yields
$$
Q1=\frac{1}{2\pi \mathrm{i}}\int_\Gamma(\lambda I-\mathbb T_{\varphi^*})^{-1}1\,d\lambda=1.
$$
By Lemma \ref{Q}, we have $Q=I$,  which is a contradiction.

\textbf{Case 2. $E\subseteq\mathbb C\backslash \mathrm{clos}~\Omega$.}\mbox{}

Choose a connected open neighborhood $V$ of
$\mathrm{clos}~{\Omega}$ such that $V\cap E=\varnothing$.
Then $\lambda I-\mathbb T_{\varphi^*}$ is a Fredholm operator on $H^2$
for every $\lambda\in V$, and its index has a constant
integer value $m$ on $V$.
For $\lambda\in\Gamma$, invertibility of
$\lambda I-\mathbb T_{\varphi^*}|_X$ implies
$$
X\subseteq \operatorname{ran}(\lambda I-\mathbb T_{\varphi^*}).
$$
Since the range on the right is closed in $H^2$, and $X$ is dense in $H^2$, we have that $\lambda I-\mathbb T_{\varphi^*}$ is surjective on $H^2$. Hence,
$$
m=\dim\ker(\lambda I-\mathbb T_{\varphi^*})\geqslant 0, \qquad \lambda\in\Gamma.
$$
By Lemma \ref{kernel}, the operator $\mathbb T_{z^m(\lambda-\varphi^*)}$ is invertible on $H^2$ for every $\lambda\in V$. Define
$$
v_\lambda=\mathbb T_{z^m(\lambda-\varphi^*)}^{-1}1, \qquad \lambda\in V.
$$
Each $v_\lambda$ has no zeros in $\mathbb D$ and depends holomorphically on $\lambda$. If $m\geqslant1$, Lemma \ref{kernel} also gives
$$
\ker(\lambda I-\mathbb T_{\varphi^*})=\left\{v_\lambda q:q\text{ is a polynomial of degree at most }m-1\right\}.
$$
If $m=0$, then $\ker(\lambda I-\mathbb T_{\varphi^*})=\{0\}$.

Choose a connected open neighborhood $W$ of $\Gamma$ contained in $V$ and in the resolvent set of $\mathbb T_{\varphi^*}|_X$, and put
$$
f_\lambda=\bigl(\lambda I-\mathbb T_{\varphi^*}|_X\bigr)^{-1}1,\qquad \lambda\in W.
$$
Then $f_\lambda$ depends holomorphically on $\lambda$ (in the norm of $X$). Since $X$ is continuously embedded in $H^2$, the same holds in the norm of $H^2$. Moreover, since
$$
(\lambda I-\mathbb T_{\varphi^*})f_\lambda=1,
$$
the definition of $v_\lambda$ yields
$$
(\lambda I-\mathbb T_{\varphi^*})(z^m v_\lambda)=\mathbb T_{z^m(\lambda-\varphi^*)}v_\lambda=1.
$$
It follows that $f_\lambda-z^m v_\lambda$ belongs to $\ker(\lambda I-\mathbb T_{\varphi^*})$. If $m\geqslant1$, by Lemma \ref{kernel}, there exist coefficients $c_j(\lambda)$ such that
$$
f_\lambda-z^m v_\lambda=\left(\sum_{j=0}^{m-1}c_j(\lambda)z^j\right)v_\lambda.
$$
Consequently,
$$
f_\lambda=q_\lambda v_\lambda,\qquad q_\lambda(z)=z^m+\sum_{j=0}^{m-1}c_j(\lambda)z^j,\qquad \lambda\in W.
$$
In particular, $q_\lambda$ is a monic polynomial of degree $m$. If $m=0$, Lemma \ref{kernel} gives $\ker(\lambda I-\mathbb T_{\varphi^*})=\{0\}$, so
$f_\lambda=v_\lambda$ and we take $q_\lambda=1$.

Suppose that $m\geqslant 1$. We first show that every zero of $q_\lambda$ lies on $\partial \D$. By Lemma \ref{nozero}, $f_\lambda$ has no zeros in
$\mathbb D$, so neither does $q_\lambda$. If $q_\lambda(a)=0$ for some $|a|>1$, then Lemma \ref{division} gives
$$
u=\frac{f_\lambda}{z-a}\in X.
$$
On the other hand,
$$
u=\frac{q_\lambda}{z-a}\,v_\lambda,
$$
and $\frac{q_\lambda}{z-a}$ is a polynomial of degree $m-1$. By Lemma \ref{kernel} again,
$$
(\lambda I-\mathbb T_{\varphi^*})u=0.
$$
Since $u\in X$ and $\lambda I-\mathbb T_{\varphi^*}|_X$ is injective, we obtain $u=0$. This implies $f_\lambda=0$, which contradicts that $(\lambda I-\mathbb T_{\varphi^*})f_\lambda=1$. Thus all zeros of $q_\lambda$ lie on $\partial \D$.

We claim that each coefficient $c_j(\lambda)$ in the following expression is analytic on $W$:
$$
q_\lambda(z)=z^m+\sum_{j=0}^{m-1}c_j(\lambda)z^j.
$$
Indeed, for any fixed $0<r<1$,
$$
c_j(\lambda)=\frac{1}{2\pi \mathrm i}\int_{|z|=r}\frac{f_\lambda(z)}{v_\lambda(z)z^{j+1}}\,dz,\qquad 0\leqslant j\leqslant m-1,
$$
and $v_\lambda$ has no zeros in $\mathbb D$. Since all zeros of the monic polynomial $q_\lambda$ lie on $\partial \D$, its constant coefficient satisfies
$|c_0(\lambda)|=1$. The maximum modulus principle implies that $c_0$ is constant on $W$. Furthermore, the location of the zeros gives
$$
q_\lambda(z)=c_0 z^m\overline{q_\lambda\bigg(\frac1{\overline z}\bigg)}.
$$
Set $c_{m}(\lambda)=1$.  Then comparing coefficients yields
$$
c_j(\lambda)=c_0\,\overline{c_{m-j}(\lambda)}, \qquad 0\leqslant j\leqslant m.
$$
Thus each $c_j(\lambda)$ is both analytic and co-analytic on the connected set $W$, and hence is constant. Therefore, $q_\lambda$ is independent of $\lambda$.

We have proved, including the case $m=0$, that there is a fixed polynomial $q$ such that
$$
f_\lambda=qv_\lambda, \qquad \lambda\in W.
$$
The function $\lambda\mapsto qv_\lambda$ is analytic on $V$ with values in $H^2$. Since $\mathrm{clos}~\Omega\subseteq V$, using Cauchy's theorem we have
$$
Q1=\frac{1}{2\pi \mathrm i}\int_\Gamma f_\lambda\,d\lambda=\frac{1}{2\pi \mathrm i}\int_\Gamma qv_\lambda\,d\lambda=0.
$$
Here, the first integral is taken in $X$, and the equality between the first and second integrals holds in $H^2$ by the continuous inclusion $X\subseteq H^2$. In particular, $Q1=0$ in $X$. Then Lemma \ref{Q}  gives $Q=0$, again a contradiction.

Thus, we conclude that $\sigma(T_\varphi)$ is connected, finishing the proof of Theorem \ref{thm:main}.
\end{proof}\vspace{3mm}
\subsection*{Conflict of Interest:} The authors declare that they have no conflict of interest.

\subsection*{Acknowledgment}
This work was supported by the National Natural Science Foundation of China
(Nos. 12271149 and   12371125), the Chongqing Natural Science Foundation (No. CSTB2024NSCQ-MSX0177), the Natural Science Foundation of Hunan Province (No. 2024JJ2008), and the Inner Mongolia Autonomous Region Science and Technology Program Project (Nos. 2025KYPT0098 and 2026KYPT0006).


\begin{thebibliography}{99}

\bibitem{ARR98}
A. Aleman, S. Richter, W. T. Ross, Pseudocontinuations and the backward shift, \emph{Indiana Univ. Math. J.}, 1998,  47: 223-276.

\bibitem{Camara2017}
M. C. C\^amara, Toeplitz operators and Wiener--Hopf factorisation: an introduction, \emph{Concr. Oper.}, 2017, 4: 130-145.

\bibitem{CP}
M. C. C\^amara, M. T. Malheiro, J. R. Partington, Kernels of unbounded Toeplitz operators and factorization of symbols, \emph{Results Math.}, 2021, 76: Paper No. 10.

\bibitem{Cao1999}
G. Cao, Fredholm properties of Toeplitz operators on Dirichlet spaces, \emph{Pacific J. Math.}, 1999, 188: 209-223.

\bibitem{CHZ2018}
G. Cao, L. He, K. Zhu, Spectral theory of multiplication operators on Hardy--Sobolev spaces, \emph{J. Funct. Anal.}, 2018, 275: 1259-1279.

\bibitem{ChenNguyen2010}
Y. Chen, Q. D. Nguyen, Toeplitz and Hankel operators with $L^{\infty,1}$ symbols on Dirichlet space, \emph{J. Math. Anal. Appl.}, 2010, 369: 368-376.

\bibitem{Conway}
J. B. Conway, \emph{A Course in Functional Analysis}, Graduate Texts in Mathematics, vol. 96, Springer, New York, 1985.



\bibitem{Douglas}
R. G. Douglas, \emph{Banach Algebra Techniques in Operator Theory}, second edition, Graduate Texts in Mathematics, vol. 179, Springer, New York, 1998.



\bibitem{Dur} P. L. Duren,  \emph{Theory of $H^p$ Spaces}, Pure and Applied Mathematics, vol. 38, Academic Press, New York, 1970.


\bibitem{Eschmeier}
J. Eschmeier, The essential spectrum of Toeplitz tuples with symbols in $H^\infty+C$, \emph{Studia Math.}, 2013, 219: 237-246.

\bibitem{FGLW}
Y. Fan, C. Gu, S. Luo, S. Wang, Toeplitz plus Hankel products and shift identities on the
Dirichlet space, preprint.


\bibitem{GZZ2023}
K. Guo, X. Zhao, D. Zheng, The spectral picture of Bergman-Toeplitz operators with harmonic polynomial symbols, \emph{Ark. Mat.}, 2023, 61: 343-374.

\bibitem{KR}
A. Kujur, M. R. Reza, Toeplitz operators on the Dirichlet space and the Brown Halmos operator identity, \emph{Banach J. Math. Anal.}, 2025, 19: Paper No. 42.

\bibitem{Lee2014}
Y. J. Lee, A Coburn type theorem for Toeplitz operators on the Dirichlet space, \emph{J. Math. Anal. Appl.}, 2014, 414: 237-242.

\bibitem{LeeZhu2011}
Y. J. Lee, K. Zhu, Sums of products of Toeplitz and Hankel operators on the Dirichlet space, \emph{Integr. Equ. Oper. Theory}, 2011, 71: 275-302.

\bibitem{LiZZ2019}
Y. Li, Z. Zhang, D. Zheng, Kernels and spectrum of Toeplitz operators on the Dirichlet space, \emph{J. Math. Anal. Appl.}, 2019, 472: 894-919.

\bibitem{LZZ}
H. Lin, Z. Zhang, D. Zheng, Spectrum, asymptotic invertibility and Szeg\H{o} type theorems of Dirichlet Toeplitz operators, \emph{Integr. Equ. Oper. Theory}, 2018, 90: Paper No. 44.

\bibitem{LX18}
S. Luo, J. Xiao, Toeplitz operator for Dirichlet space through Sobolev multiplier algebra, \emph{Taiwanese J. Math.}, 2018, 22: 383-399.


\bibitem{McS} G. McDonald,  C. Sundberg, Toeplitz operators on the disc, \emph{Indiana Univ. Math. J.},  1979,  28: 595-611.


\bibitem{RochbergWu1992}
R. Rochberg, Z. Wu, Toeplitz operators on Dirichlet spaces, \emph{Integr. Equ. Oper. Theory}, 1992, 15: 325-342.

\bibitem{S}
M. Schechter, Invariance of the essential spectrum, \emph{Bull. Amer. Math. Soc.}, 1965, 71: 365-367.

\bibitem{SZ2010}
C. Sundberg, D. Zheng, The spectrum and essential spectrum of Toeplitz operators with harmonic symbols, \emph{Indiana Univ. Math. J.}, 2010, 59: 385-394.

\bibitem{Vukotic2004}
D. Vukoti\'{c}, A note on the range of Toeplitz operators, \emph{Integr. Equ. Oper. Theory}, 2004, 50: 565-567.

\bibitem{Widom}
H. Widom, On the spectrum of a Toeplitz operator, \emph{Pacific J. Math.}, 1964, 14: 365-375.

\bibitem{Yu10}
T. Yu, Toeplitz operators on the Dirichlet space, \emph{Integr. Equ. Oper. Theory}, 2010,  67: 163-170.

\bibitem{ZZ2016}
X. Zhao, D. Zheng, The spectrum of Bergman Toeplitz operators with some harmonic symbols, \emph{Sci. China Math.}, 2016, 59: 731-740.

\bibitem{Zhu}
K. Zhu, \emph{Operator Theory in Function Spaces}, second edition, Mathematical Surveys and Monographs, vol. 138, American Mathematical Society, Providence, RI, 2007.

\end{thebibliography}
\end{document}